\documentclass[10pt]{amsart}
\usepackage{graphicx}
\usepackage{amscd}
\usepackage{amsmath}
\usepackage{amsthm}
\usepackage{amsfonts}
\usepackage{amssymb}
\usepackage{mathrsfs}
\usepackage{bm}
\usepackage{enumerate}
\usepackage{xcolor}
\usepackage[colorlinks, citecolor=blue, linkcolor=red, pdfstartview=FitB]{hyperref}
\usepackage[latin1]{inputenc}

\usepackage{tikz}
\usepackage{tikz-cd}
\usepackage{caption}
\usetikzlibrary{decorations.markings}
\usepackage{lipsum}
\usepackage{mathrsfs}

\usepackage{marginnote}	
\usepackage{soul} 			

\newcommand{\bC}{{\mathbb{C}}}

\newcommand{\bM}{{\mathbb{M}}}

\newcommand{\bR}{{\mathbb{R}}}

  \newcommand{\R}{{\mathcal{R}}}

\newcommand{\fH}{{\mathfrak{H}}}

\newcommand{\rB}{\mathrm{B}}
\newcommand{\rC}{\mathrm{C}}
\newcommand{\rD}{\mathrm{D}}

\newcommand{\eps}{\varepsilon}
\renewcommand{\phi}{\varphi}

\newcommand{\upchi}{{\raise.35ex\hbox{$\chi$}}}

\newcommand{\Def}{\mathscr{D}}
\newcommand{\Ten}{\mathscr{T}}

\newcommand{\mycomment}[1]{}

\newcommand{\qand}{\quad\text{and}\quad}

\newcommand{\id}{\operatorname{id}}

\newcommand{\OA}{\operatorname{OA}}

\newcommand{\Aut}{\operatorname{Aut}}

\newtheorem{lemma}{Lemma}[section]
\newtheorem{theorem}[lemma]{Theorem}
\newtheorem{proposition}[lemma]{Proposition}
\newtheorem{corollary}[lemma]{Corollary}
\newtheorem{theoremx}{Theorem}

\theoremstyle{definition}

\newtheorem{example}{Example}

\date{\today}

\author{Rapha\"el Clou\^atre}
\address{Department of Mathematics, University of Manitoba, Winnipeg, Manitoba, Canada R3T 2N2}
\email{raphael.clouatre@umanitoba.ca\vspace{-2ex}}

\author{Edward Timko}
\address{Department of Mathematics and Statistics, University of Windsor, Windsor, Ontario, Canada}
\email{edward.timko@uwindsor.ca\vspace{-2ex}}
\thanks{The authors were partially supported by NSERC Discovery Grants.}


\title[Strict quantizations from deformations]{Strict quantizations from deformations of operator algebras}
\begin{document}
\begin{abstract}
Given a Hochschild $2$-cocycle $\Delta$ defined on a subalgebra $A$ of a commutative $\rC^*$-algebra $C$, the associated deformed algebra structure $\Def$ on $A\times C$ can be used to produce an operator space quantization of $\Delta$. Through a careful analysis of the free operator algebra of $\Def$, we show that a \emph{strict} quantization in the sense of Rieffel can be obtained in this fashion, provided that certain natural complete boundedness conditions are met.  Alternatively, when $\Delta$ is of finite differential rank, we construct a concrete strict quantization  inside  a matrix algebra over $C$. As an application, we  give a new proof of the existence of strict quantizations for finite-dimensional, parallelizable, almost Poisson manifolds.
\end{abstract}
\maketitle

\section{Introduction}
The general theme of this paper is that of quantizations. 
Dirac's correspondence principle suggests a method for quantizing classical theories of physics, 
whereby classical Poisson brackets are recovered as limits of algebraic commutators,
as done in the canonical quantization of momentum and position.

Let us recount some of the details, referring the reader to \cite[Ch. II]{landsman1998},\cite{kontsevich2003} for further information.
Let $A$ be an algebra over $\bC$.  
Throughout the paper, we use the following standard notation for commutators and symmetrized products:
\[
  [a,b]=ab-ba \qand a\circ b=(ab+ba)/2 \quad \text{for } a,b\in A.
\]
Assume that we are given a Poisson bracket $\{\cdot,\cdot\}:A\times A\to A$.
The basic idea  of the correspondence principle is to ``deform'' the algebraic structure of $A$ along a certain small positive parameter $\hbar$ to obtain a family $\{(Q_{\hbar},\pi_{\hbar})\}_{\hbar>0}$ where $Q_{\hbar}$ is an algebra and $\pi_{\hbar}:A\to Q_{\hbar}$ is a linear map satisfying
\begin{equation}\label{Eq:Dirac}
  \frac{1}{i\hbar}[\pi_{\hbar}(a),\pi_{\hbar}(b)]\approx \pi_{\hbar}(\{a,b\}), \quad a,b\in A
\end{equation}
for small $\hbar$.
The family $\{(Q_\hbar,\pi_\hbar)\}_{\hbar}$ is then called a \emph{deformation quantization} of $\{\cdot,\cdot\}$.

In the purely algebraic context, there is a standard formal approach to making this approximation precise.
Namely, we take $Q_{\hbar}$ to be the algebra of formal power series in the parameter $\hbar$ with coefficients in $A$,
and aim to define a product $*$ on $Q_{\hbar}$ in such a way that, for $a,b\in A$, the constant term of $a*b-b*a$ vanishes
while the linear term is $\{a,b\}\hbar$.
When $A$ is a  Poisson algebra associated to a finite-dimensional manifold,
such a formal deformation quantization always exists, as shown in seminal work by Kontsevich \cite{kontsevich2003}.

In a different direction, one may wish to endow the algebras $Q_\hbar$ with topologies so that the approximation \eqref{Eq:Dirac} may be understood as a usual limit.
In line with the  mathematical framework of quantum mechanics, it is then natural to seek a family $\{(Q_{\hbar},\pi_{\hbar})\}_{\hbar>0}$ where each $Q_\hbar$ is an operator space, or ideally a $\rC^*$-algebra.

Let us be more precise and describe the general context in which we work. Let $C$ be a commutative $\rC^*$-algebra and let $A\subset C$ be a $*$-subalgebra. Let $\Delta:A\times A\to C$ be an antisymmetric bilinear map that is also a \emph{Hochschild $2$-cocycle}, i.e
\[
f \Delta (g,h)+\Delta(f,gh)=\Delta(f,g)h+\Delta(fg,h)
\]
for every $f,g,h\in A$.  Let $E$ be an operator space structure on $A$, possibly different from the operator algebra structure coming from the ambient $\rC^*$-algebra $C$, and such that the inclusion $E\to C$ is completely contractive. Let $G$ be a topological group and let $\alpha:G\to \Aut(C)$ be a group action with the following properties:
\begin{enumerate}
\item[{\rm (A1)}] for each $x\in G$, the map  $\alpha_x:C\to C$ is a completely isometric algebraic isomorphism,
\item[{\rm (A2)}] for each $x\in G$,  $\alpha_x(A)=A$ and the map $\alpha_x:E\to E$ is completely isometric,
\item[{\rm (A3)}] for each $a\in C$, the map $x\mapsto \alpha_x(a)$ is continuous from $G$ into $C$,
\item[{\rm (A4)}]  for each $f\in A$, the map $x\mapsto \alpha_x(f)$ is continuous from $G$ into $E$.
\end{enumerate}
Properties (A3) and (A4) can be rephrased as saying that the action $\alpha:G\to \Aut(C)$ is \emph{continuous} and that it restricts to a continuous action on $E$.
Assume that $\Delta$ is \emph{$G$-equivariant}, in the sense that
\[
\Delta(\alpha_x(f),\alpha_x(g))=\alpha_x(\Delta(f,g))
\]
for $x\in G$ and $f,g\in A$. 

We summarize all of these properties by saying that the tuple $(C,E,\Delta,G,\alpha)$ is a \emph{classical setting}. Natural examples will be examined in detail in Subsections \ref{SS:diff} and \ref{SS:poisson} below. 
In  situations of physical relevance, $\Delta$ is often taken to be a Poisson bracket, in which case one may think of a classical setting as some model of classical physics that one wants to ``quantize".

We now explain what such a quantization procedure entails. Let $I\subset \bR\setminus \{0\}$ be a set  containing $0$ in its closure. For each $\hbar\in I$, let $Q_\hbar$ be an operator space that is also an algebra over $\bC$, let $\beta^\hbar:G\to \Aut(Q_\hbar)$ be a continuous  action by completely isometric algebra isomorphisms, and let $\pi_\hbar:C\to Q_\hbar$ be a linear map. We say that the parametrized family $\{(Q_\hbar,\pi_\hbar, \beta^\hbar)\}_{\hbar\in I}$ is an \emph{equivariant operator space quantization} of  the classical setting $(C,E,\Delta,G,\alpha)$ provided that, for each $f,g\in A$:
\begin{enumerate}
  \item[(Q1)] $\hbar\mapsto \|\pi_\hbar(f)\|$ is continuous on $I$ and $\lim_{\hbar \to 0} \|\pi_\hbar(f)\|=\|f\|_C$,
  \item[(Q2)]  $(\beta^\hbar_x\circ \pi_\hbar)(f)=(\pi_\hbar \circ \alpha_x)(f)$ for every $x\in G$,
  \item[(Q3)] the family of maps $\{\pi_\hbar\}$ satisfies \emph{Dirac's condition}, i.e
    \[
      \lim_{\hbar\to 0}\left\|\frac{1}{i\hbar}[\pi_\hbar(f),\pi_\hbar(g)]-\pi_\hbar(\Delta(f,g))\right\|=0.
    \]
\end{enumerate}
In addition,  we shall say that the quantization $\{(Q_\hbar,\pi_\hbar, \beta^\hbar)\}_{\hbar\in I}$ 
\begin{enumerate}
 \item[(Q4)]  is \emph{faithful} if each $\pi_\hbar$ is injective;
  \item[(Q5)]  satisfies \emph{von Neumann's condition} if
  \[
    \lim_{\hbar\to 0} \left\|\pi_\hbar(f)\circ \pi_\hbar(g)-\pi_\hbar(f\circ g) \right\|=0, \quad f,g\in A.
  \]
\end{enumerate}
When each $Q_\hbar$ is an operator algebra, then we say that
$\{(Q_\hbar,\pi_\hbar, \beta^\hbar)\}_{\hbar\in I}$ is a \emph{strict quantization} of  the classical setting $(C,E,\Delta,G,\alpha)$.  Since any operator algebra may be represented as a subalgebra of a $\rC^*$-algebra \cite{BRS1990},
a strict quantization could be defined by the requirement that $Q_{\hbar}$ be a $\rC^*$-algebra instead,
as is often done (see for instance \cite{rieffel1990} and \cite{landsman1998}).

There are other common restrictions that one may wish to place on quantizations. For instance, when each $Q_\hbar$ is a $\rC^*$-algebra,  a quantization is said to be \emph{hermitian} if each $\pi_\hbar$ is $*$-preserving.  This is implicitly assumed, for example, in \cite{landsman1998}. In addition, the terminology \emph{strict deformation quantization} typically refers to the requirement that each  $\pi_{\hbar}(A)$ is a subalgebra of $Q_{\hbar}$. 
In line with \cite{rieffel1998} and \cite{li2005}, we allow for greater flexibility and do not require either of these conditions in our results. The reader can consult \cite{hawkins2008} for a detailed discussion of the various properties of quantizations often considered in the literature.


Following their introdution by Rieffel, strict quantizations were successfully constructed in a variety of cases: see \cite{rieffel1989},\cite{rieffel1990},\cite{rieffel1990lie},\cite{rieffel1993},\cite{nagy2000},\cite{LR2001},\cite{bielavsky2002},\cite{NNP2003},\cite{li2005},\cite{DvdV2024} and references therein. Earlier results include the Moyal quantization \cite{moyal1949} as well as the Berezin--Toeplitz quantization \cite{berezin1973}. Notably, Rieffel's theory also has connections with the theory of quantum groups \cite{wang1999},\cite{NT2014}.

From the point of view of mathematical physics, it is desirable to construct quantizations in the setting of field theory. Even in the simplest setting of the free scalar field \cite[Section X.7]{RS1975II}, the underlying manifold is the infinite-dimensional Fr\' echet space $\rC^\infty(\bR^4)$ and the canonical bracket is quite a bit more complicated than the standard commutation relations, precluding a direct application of the results from \cite{kontsevich2003} and \cite{li2005}. Some constructions of analytic objects (such as topological algebras or even $\rC^*$-algebras) starting from formal deformation quantizations or perturbative methods, can be found in the literature \cite[Section 5.1]{rejzner2016}, \cite{BF2020}. These constructions do not yield quantizations in the sense of our paper, however, and so they do not seem to overlap  with our work in here. While we do not construct quantizations in the generality of Fr\' echet spaces, some of our results allow us to move past the finite-dimensional setting and to implement the machinery of operator space quantizations in the setting of normed spaces, for example (see Corollary \ref{C:normedspace}). 

The paper is organized as follows. 
In Section \ref{S:osquant}, we utilize techniques from the theory of deformations of algebras \cite{witherspoon2019} to define, given two positive parameters $\gamma$ and $\nu$, an operator space $\Def(C,E,\Delta,\gamma,\nu)$ with a  product depending on the cocycle $\Delta$. Our first main result is Theorem \ref{T:genosquant}, which we summarize below.

\begin{theoremx}\label{T:A}
Any classical setting admits a faithful, equivariant operator space quantization satisfying von Neumann's condition. 
\end{theoremx}

As an application, we show in Corollary \ref{C:normedspace} that certain natural differential cocycles  on normed spaces admit well-behaved operator space quantizations.

Next, one may wonder whether Theorem \ref{T:A} may be improved to yield a strict quantization. This seems particularly plausible in light of Proposition \ref{P:cbmult}, which shows that the multiplication map on $\Def(C,E,\Delta,\gamma,\nu)$ is completely bounded whenever the multiplication map on $E$ and $\Delta$ are both completely bounded. In turn, an important theorem of Blecher \cite{blecher1995} then implies that $\Def(C,E,\Delta,\gamma,\nu)$ is completely boundedly isomorphic to an operator algebra. In Section \ref{S:strict}, we carry out this plan through a delicate analysis of Blecher's construction in our case of interest (Theorem \ref{T:Blecher}), and obtain the following consequence (see Corollary \ref{C:strictcb}).

\begin{theoremx}\label{T:B}
Let $(C,E,\Delta,G,\alpha)$ be a classical setting, with $E$ norm separable.  Assume that the multiplication map on $E$ is  completely bounded and  that $\Delta:E\times E\to C$ is completely bounded. Then, there are $\delta>0$, a countable set $S\subset (0,\delta)$ and a faithful, $G$-equivariant strict quantization $\{(Q_{\hbar},\pi_\hbar,\beta^\hbar)\}_{\hbar\in (0,\delta)\setminus S}$.
\end{theoremx}

The construction involved in the proof Theorem \ref{T:B} is quite abstract: each $Q_\hbar$ is a quotient of  the so-called \emph{free operator algebra} $\OA_1(\Def(C,E,\Delta,1/2,\hbar^{-1/3}))$. 
In Section \ref{S:finiterank}, we remedy this suboptimal feature for cocycles of the form 
\[
  \Delta(f,g)=\sum_{i,j=1}^r \sigma_{ij}\delta_i(f)\delta_j(g), \quad f,g\in A
\]
where  $\Sigma=[\sigma_{ij}]\in \bM_r(C)$ is  antisymmetric, and each $\delta_i:A\to C, 1\leq i\leq r$ is a  derivation. Letting $\delta=(\delta_1,\ldots,\delta_r)$, we identify an appropriate version of equivariance for the pair $(\delta,\Sigma)$. In Lemma \ref{L:rho}, we then construct explicit equivariant representations of $\Def(C,E,\Delta,\gamma,\nu)$ on $\bM_{2+r}(C)$, and use them to  establish the following (see Theorem \ref{T:strictquantalg}).

\begin{theoremx}\label{T:C}
Let $(C,E,\Delta,G,\alpha)$ be a classical setting. Assume that the pair $(\delta,\Sigma)$ is $G$-equivariant and that each  $\delta_i:E\to C$ is bounded. Then, there is a $G$-equivariant, faithful, strict  quantization $\{(\bM_{2+r}(C),\pi_\hbar,\beta^\hbar)\}_{0<\hbar<1}$.
\end{theoremx}

Finally, in Subsection \ref{SS:poisson} we apply Theorem \ref{T:C} to  parallelizable almost Poisson manifolds, and in Corollary \ref{C:Poisson}  exhibit strict quantizations for them. The existence of such quantizations was first established for general almost Poisson manifolds by Li in \cite{li2005}, but our approach as a whole is quite different.

\subsection*{AI declaration} AI tools were used only for literature search in this work. All mathematical ideas and proofs were obtained by the authors without AI assistance.
\section{Deformations of operator algebras}\label{S:osquant} 

\subsection{Algebraic structure}
Let $C$ be a commutative $\rC^*$-algebra and let $A\subset C$ be a  $*$-subalgebra.
Let $\Delta:A\times A\to C$ be a Hochschild $2$-cocycle, as defined in the introduction above.
Given a positive real parameter $\gamma$, it is clear that $i\gamma\Delta$ is another such cocycle.
As is well-known (see for instance \cite[Chapter 5]{witherspoon2019}), 
we may define an associative product $*_\gamma$ on the vector space $A\times C$ by setting
\[
  (f,a)*_\gamma(g,b)=(fg,fb+ag+i\gamma\Delta(f,g))
\]
for every $f,g\in A$ and $a,b\in C$. This also gives a product on every matrix level $\bM_d(A\times C)$ where $d$ is a positive integer. Indeed, given $[f_{k\ell}],[g_{k\ell}]\in \bM_d(A)$ and $[a_{k\ell}],[b_{k\ell}]\in \bM_d(C)$, we have
\begin{align*}
[(f_{k\ell},a_{k\ell})]*_\gamma [(g_{k\ell},b_{k\ell})]&=\left[\sum_{r=1}^d (f_{kr},a_{kr})*_\gamma (g_{r\ell},b_{r\ell})\right]\\
&=\left[\sum_{r=1}^d (f_{kr}g_{r\ell}, f_{kr}b_{r\ell}+a_{kr}g_{r\ell}+i\gamma \Delta(f_{kr},g_{r\ell})) \right]
\end{align*}
so, upon identifying $\bM_d(A\times C)\cong \bM_d(A)\times \bM_d(C)$, we find
\begin{equation}\label{Eq:multmat}
[(f_{k\ell},a_{k\ell})]*_\gamma [(g_{k\ell},b_{k\ell})]=\left([f_{k\ell}][g_{k\ell}],[f_{k\ell}][b_{k\ell}]+[a_{k\ell}][g_{ik\ell}]+\left[\sum_{r=1}^d i\gamma \Delta(f_{kr},g_{r\ell})) \right]\right).
\end{equation}

\subsection{Operator space structure}
Let $E$ be an operator space structure on $A$, possibly distinct from the operator algebra structure inherited from the inclusion $A\subset C$.  Let $\nu>0$. For an integer $d\geq 1$ and $[(f_{k\ell},a_{k\ell})]\in \bM_d(A\times C)$, we define
 \[
   \|[(f_{k\ell},a_{k\ell})]\|_{E,\nu}=\max\{\nu\|[f_{k\ell}]\|_{\bM_d(E)}, \|[a_{k\ell}]\|_{\bM_d(C)}\}.
 \]
It is readily verified that this defines an operator space structure on $A\times C$ \cite[Paragraph 1.2.17]{blecher2004operator}. The algebra $A\times C$ with the product $*_\gamma$ and operator space structure  defined above will be denoted throughout the paper  by $\Def(C,E,\Delta,\gamma,\nu)$.

As of yet, no compatibility relation has been assumed between the operator space structures and the multiplicative structure. In particular, $\Def(C,E,\Delta,\gamma,\nu)$ may not be an abstract operator algebra, in the sense that it may not satisfy the Blecher--Ruan--Sinclair axioms \cite[Corollary 16.7]{paulsen2002}.  We examine this issue more carefully. 
We say that a bilinear map $\beta:E\times E\to C$ is \emph{completely bounded} if there is a constant $K>0$ such that
\[
  \left\|\left[\sum_{r=1}^d \beta(f_{kr},g_{r\ell})\right]\right\|_{\bM_d(C)}\leq K \|[f_{k\ell}] \|_{\bM_d(E)} \|[g_{k\ell}] \|_{\bM_d(E)}
\]
for every $d\geq 1$ and every pair of matrices $[f_{k\ell}],[g_{l\ell}]\in \bM_n(A)$. The smallest such constant $K>0$ will be referred to as the completely bounded norm of $\beta$, which we naturally denote by $\|\beta\|_{cb}$. 


\begin{proposition}\label{P:cbmult}
Assume that the inclusion $E\to C$ is completely contractive, that the multiplication map on $E$ has completely bounded norm at most $K>0$ and that the bilinear map $\Delta:E\times E\to C$ is completely bounded.  Then, the multiplication map on $\Def(C,E,\Delta,\gamma,\nu)$ has completely bounded norm at most $\frac{1}{\nu}\left(2+K+\frac{\gamma}{\nu}\|\Delta\|_{cb}\right)$. 
\end{proposition}
\begin{proof}
  Given $[x_{k\ell}],[y_{k\ell}]\in \bM_d(\Def(C,E,\Delta,\gamma,\nu))$, there are $[f_{k\ell}],[g_{k\ell}]\in \bM_d(A)$ and $[a_{k\ell}],[b_{k\ell}]\in \bM_d(C)$ such that
 $x_{k\ell}=(f_{k\ell}, a_{k\ell})$ and $y_{k\ell}=(g_{k\ell},b_{k\ell})$ for every $1\leq k,\ell\leq d$.
On one hand, we obtain
\begin{align*}
\nu \left\|\left[ \sum_{r=1}^d f_{kr}g_{r\ell}\right]\right\|_{\bM_d(E)}\leq \nu K \|[f_{k\ell}]\|_{\bM_d(E)}\|[g_{k\ell}]\|_{\bM_d(E)}\leq  \frac{K}{\nu}\|[x_{k\ell}]\|_{E,\nu}\|[y_{k\ell}]\|_{E,\nu}
\end{align*}
and on the other,
\begin{align*}
  &\left\|\left[\sum_{r=1}^d (f_{kr}b_{r\ell}+a_{kr}g_{r\ell}+ i \gamma\Delta(f_{kr},g_{r\ell}))\right] \right\|_{\bM_d(C)}\\
&\leq  \left\|[f_{k\ell}][b_{k\ell}] \right\|_{\bM_d(C)}+ \left\|[a_{k\ell}][g_{k\ell}] \right\|_{\bM_d(C)}+\gamma\left\|\left[\sum_{r=1}^d \Delta(f_{kr},g_{r\ell})\right] \right\|_{\bM_d(C)}\\
&\leq  \|[f_{k\ell}]\| _{\bM_d(C)}\|[b_{k\ell}] \|_{\bM_d(C)}+ \|[a_{k\ell}\|_{\bM_d(C)} \|[g_{k\ell}] \|_{\bM_d(C)}\\
&+\gamma\| \Delta\|_{cb}  \|[f_{k\ell}]\|_{\bM_d(E)}\|[g_{k\ell}]\|_{\bM_d(E)}\\
&\leq  \|[f_{k\ell}]\| _{\bM_d(E)}\|[b_{k\ell}] \|_{\bM_d(C)}+ \|[a_{k\ell}\|_{\bM_d(C)} \|[g_{k\ell}] \|_{\bM_d(E)}\\
&+\gamma \| \Delta\|_{cb}  \|[f_{k\ell}]\|_{\bM_d(E)}\|[g_{k\ell}]\|_{\bM_d(E)}\\
&\leq  \frac{1}{\nu}\left(2+\frac{\gamma}{\nu}\|\Delta\|_{cb}\right) \|[x_{k\ell}]\| _{E,\nu}\|[y_{k\ell}] \|_{E,\nu}
\end{align*}
where we used the fact that the inclusion $E\to C$ is completely contractive and that the multiplication on the $\rC^*$-algebra $C$ is completely contractive.
Therefore, by virtue of \eqref{Eq:multmat} we conclude that
\begin{align*}
  &\|[x_{k\ell}]* [y_{k\ell}]\|_{E,\nu}\leq \frac{1}{\nu}\left(2+K+\frac{\gamma}{\nu}\|\Delta\|_{cb}\right) \|[x_{k\ell}]\|_{E,\nu}\|[y_{k\ell}]\|_{E,\nu}.
\end{align*}
\end{proof}
In particular $\Def(C,E,\Delta,\gamma,\nu)$ is completely boundedly isomorphic to an operator algebra by virtue of Blecher's theorem \cite[Theorem 19.5]{paulsen2002}.

\subsection{Group action}
Next, let $G$ be a topological group and let $\alpha:G\to \Aut(C)$ be a group action satisfying properties (A1)--(A4) from the introduction.
%
Suppose also that $\Delta$ is $G$-equivariant, in the sense that
\[
\Delta(\alpha_x(f),\alpha_x(g))=\alpha_x(\Delta(f,g)),\quad f,g\in A.
\]
For $x\in G$, define $ \widehat{\alpha}_x:A\times C\to A\times C$ as
\begin{equation}\label{Eq:hatalpha}
\widehat{\alpha}_x(f,a)=(\alpha_x (f),\alpha_x(a)), \quad f\in A,a\in C.
\end{equation}
For $f,g\in A$ and $a,b\in C$, we compute
  \begin{align*}
\widehat{\alpha}_x((f,a)*_\gamma (g,b))&=\widehat{\alpha}_x(fg,fb+ag+i\gamma \Delta(f,g))\\
&=(\alpha_x(f)\alpha_x(g),\alpha_x(f)\alpha_x(b)+\alpha_x(a)\alpha_x(g)+i\gamma \Delta(\alpha_x(f),\alpha_x(g)))\\
&=\widehat{\alpha}_x(f,a)*_\gamma \widehat{\alpha}_x(g,b).
  \end{align*}
Thus, $\widehat\alpha_x$ is an automorphism of $\Def(C,E,\Delta,\gamma,\nu)$.
From our assumptions on $\alpha$, we easily see that $\widehat\alpha:G\to \Aut(\Def(C,E,\Delta,\gamma,\nu))$ is a continuous action by completely isometric isomorphisms.

\subsection{Operator space quantizations}
 
 Our construction of quantizations hinges on the following algebraic formulas.

\begin{lemma}\label{L:algformula}
  Assume $\Delta$ is antisymmetric. Let $\lambda:C\to A$ be a linear map such that $\lambda|_A=\id$.
  Let $\eps>0$, and define $\theta:C\to A\times C$ by setting
  \[
    \theta(a)=(\eps \lambda(a),a),\quad a\in C.
  \]
  Then, for $\hbar>0$ we have
  \[
    \frac{1}{i\hbar}[\theta(f),\theta(g)]-\theta(\Delta(f,g))=\left(-\eps\lambda(\Delta(f,g)),\left(\frac{2\eps ^2\gamma}{\hbar}-1\right)\Delta(f,g)\right)
  \]
  and
  \[
    \theta(f)\circ\theta(g)-\theta(fg)=\left((\eps^2-\eps)fg,(2\eps-1)fg\right).
  \]
  for every $f,g\in A$.
\end{lemma}
\begin{proof}
  Let $f,g\in A$. Using that $\lambda|_A=\id$, we find
  \[
    \theta(f)*_\gamma\theta(g)=\left(\eps^2 fg,2\eps fg+ i\eps^2 \gamma \Delta(f,g)\right).
  \]
  The antisymmetry of $\Delta$ and the commutativity of $A$ imply
  \[
    [\theta(f),\theta(g)]=\left(0,2i\eps ^2 \gamma \Delta(f,g)\right) 
  \]
  and
  \[
    \theta(f)\circ \theta(g)=\left(\eps^2fg,2\eps fg\right).
  \]
  The desired formulas are now easily verified.
\end{proof}

We now arrive at the main result of this section.

\begin{theorem}\label{T:genosquant}
Any classical setting $(C,E,\Delta,G,\alpha)$  admits a faithful, $G$-equivariant operator space quantization $\{(Q_\hbar,\pi_\hbar,\alpha^\hbar)\}_{0<\hbar<1}$ satisfying von Neumann's condition. 
If we assume in addition that $\Delta$ and  the multiplication on $E$ are both completely bounded, then  each $Q_\hbar$ can be chosen to be completely boundedly isomorphic to an operator algebra.
\end{theorem}
\begin{proof}
For $0<\hbar<1$, let \[Q_\hbar=\Def(C,E,\Delta,2\hbar, \hbar).\]
As mentioned in the remark following Proposition \ref{P:cbmult}, $Q_\hbar$ is completely boundedly isomorphic to an operator algebra, provided that  $\Delta$ and  the multiplication on $E$ are both completely bounded.

Let $\alpha^\hbar:G\to \Aut(Q_\hbar)$ be the continuous action by completely isometric isomorphisms obtained from $\alpha$  as in \eqref{Eq:hatalpha}. Let $\lambda:C\to A$ be a linear map such that $\lambda|_A=\id$ and define $\pi_\hbar:C\to Q_\hbar$ as
\[
\pi_\hbar(a)=\left(\frac{1}{2}\lambda(a), a\right), \quad a\in C.
\]
Clearly, $\pi_\hbar$ is injective and $\pi_\hbar|_A$ is $G$-equivariant. For $0<\hbar<1$ and $f\in A$, we have
\[
\|\pi_\hbar(f)\|=\max\{\hbar \|f\|_{E},\|f\|_C\}
\]
so the function $\hbar\mapsto \|\pi_\hbar(f)\|$ is continuous and
\[
\lim_{\hbar\to 0}\|\pi_\hbar(f)\|=\|f\|_C.
\]
Finally, using Lemma \ref{L:algformula}, for $0<\hbar<1$ and $f,g\in A$ we see that
\begin{align*}
\left\| \frac{1}{i\hbar}[\pi_{\hbar}(f),\pi_\hbar(g)]-\pi_\hbar(\Delta(f,g))\right\|_{E,\hbar}&=\left\| \left(-\frac{1}{2}\lambda(\Delta(f,g)),0\right)\right\|_{E,\hbar}\\
&=\frac{\hbar}{2} \| \lambda(\Delta(f,g))\|_{E}
\end{align*}
and
\begin{align*}
\left\| \pi_{\hbar}(f)\circ\pi_\hbar(g)-\pi_\hbar(f\circ g)\right\|_{E,\hbar}&=\left\| \left(-\frac{1}{4}fg,0\right)\right\|_{E,\hbar}=\frac{\hbar}{4} \| g\|_{E}
\end{align*}
so that both Dirac's and von Neuman's conditions hold. We conclude that \[\{(Q_\hbar,\pi_\hbar,\alpha^\hbar)\}_{0<\hbar<1}\] is the desired quantization.
\end{proof}

The map $\lambda$ in the proofs above is easily seen to exist on algebraic grounds, but it is typically discontinuous. This oddity is of no consequence for the construction of quantizations, however, since the defining conditions are concerned with the subalgebra $A$, on which $\lambda$ acts as the identity.

One may wonder if more structured quantizations could be obtained using this approach. As far as strict deformation quantizations are concerned, there are known obstructions. For instance  Rieffel's ``no-go" theorem \cite[Theorem 7.1]{rieffel1989} shows that if one requires a stronger version of $G$-equivariance, then strict deformations quantizations may fail to exist when $A$ is the algebra of smooth functions on the $2$-sphere. On the other hand, in Section \ref{S:strict} below, we will see how  equivariant strict  quantizations can be obtained quite generally provided that certain complete boundedness conditions are met, albeit at the expense of some of the additional features afforded by Theorem \ref{T:genosquant}.

\subsection{Application: differential cocycles on normed spaces}\label{SS:diff}  

Let $X$ be a normed space with dual space $X^*$.
Let us recall some basic definitions of differential calculus in this setting.

Let $f:X\to\bC$ be a function and  $x\in X$.
For  $\xi\in X$, consider the function $g_{x, \xi}:\bR \to \bC$ defined as
\[
  g_{x,\xi}(t)=f(x+t\xi).
\]
We define
\[
  f'(x)[ \xi]=\frac{d g_{x, \xi}}{dt}(0)
\]
whenever the derivative on the right-hand side exists. 
We write $f\in \rC^1(X)$ when the function 
\[
(x, \xi)\mapsto f'(x)[\xi]
\] is continuous on $X\times X$.   In this case, a standard argument based on the Mean Value Theorem implies that $f'(x)$ is linear for each $x\in X$. Thus, when $f\in \rC^1(X)$ we have $f'(x)\in  X^*$ for each $x\in X$, and the map $f':X\to X^*$ is weak-$*$ continuous.

Let $\rB(X)$ denote the $\rC^*$-algebra of bounded continuous functions on $X$, equipped with the supremum norm.
Let $\rC^1_b(X)\subset \rB(X)$ denote the $*$-subalgebra of functions $f\in\rC^1(X)$ such that the quantity
\[
\|f\|=\max \left\{\sup_{x\in X}|f(x)|, \sup_{x\in X}\|f'(x)\|_{X^*}\right\}
\]
is finite.
In this way, $\rC^1_b(X)$ is a normed space, and we further endow it with its minimal operator space structure \cite[Paragraph 1.2.22]{blecher2004operator}. The inclusion $\rC^1_b(X)\to \rB(X)$ is clearly contractive, and hence completely contractive since $\rB(X)$ is a commutative $\rC^*$-algebra  \cite[Paragraph 1.2.6]{blecher2004operator}.

\begin{lemma}\label{L:cbC1}
The completely bounded norm of the multiplication map on $\rC^1_b(X)$ is at most $2$.
\end{lemma}
\begin{proof}
Let $\mu:\rC^1_b(X)\times \rC^1_b(X)\to \rC^1_b(X)$ be the multiplication map. 
Equip $X$ with its maximal operator space structure \cite[Paragraph 1.2.22]{blecher2004operator}. Then, $X^*$ is equipped with its minimal operator space structure \cite[Paragraph 1.4.12]{blecher2004operator}. For $x\in X$, let $\eps_x:\rB(X)\to \bC$ and $\delta_x:\rC^1_b(X)\to X^*$ be the linear maps defined as
\[
\eps_x(a)=a(x) \qand \delta_x(f)=f'(x)
\]
for $a\in \rB(X), f\in \rC^1_b(X)$. By definition of the norms, we see that $\eps_x$ and $\delta_x$ are both contractive. 
Since both $\bC$ and $X^*$ are minimal operator spaces, these maps are in fact completely contractive. Let $n\geq 1$ and $f_1,\ldots,f_n,g_1,\ldots,g_n\in \rC^1_b(X)$. 
Put $s=\sum_{k=1}^n f_k g_k$, along with
\[
\Phi=\begin{bmatrix} f_1 & \cdots & f_n \end{bmatrix}\in \bM_{1,n}(\rC^1_b(X)) \qand \Psi=\begin{bmatrix} g_1\\ \vdots\\g_n\end{bmatrix}\in \bM_{n,1}(\rC^1_b(X)).
\]
 For $x\in X$ we have
 \[
 s(x)=\eps_x^{(1,n)}(\Phi) \eps_x^{(n,1)}(\Psi)
 \]
 and
\[
 s'(x)=\delta_x^{(1,n)}(\Phi)\eps_x^{(n,1)}(\Psi)+\eps_x^{(1,n)}(\Phi) \delta_x^{(n,1)}(\Psi).
\]
Completely contractivity of $\delta_x$ and $\eps_x$ implies
\[
|s(x)|\leq  \|\Phi\|_{\bM_{1,n}(\rC^1_b(X))} \|\Psi\|_{\bM_{n,1}(\rC^1_b(X))}
\]
and
\begin{align*}
\|s'(x)\|&\leq 2 \|\Phi\|_{\bM_{1,n}(\rC^1_b(X))} \|\Psi\|_{\bM_{n,1}(\rC^1_b(X))}.
\end{align*}
Hence 
\[
\left\|\sum_{k=1}^n f_k g_k \right\|_{\rC^1_b(X)}\leq 2 \|\Phi\|_{\bM_{1,n}(\rC^1_b(X))} \|\Psi\|_{\bM_{n,1}(\rC^1_b(X))}
\]
so the induced linear map $\tilde\mu: \rC^1_b(X)\otimes\rC^1_b(X)\to \rC^1_b(X)$ satisfies $\|\tilde\mu\|\leq 2$ when $\rC^1_b(X))\otimes \rC^1_b(X)$ is equipped with the Haagerup tensor norm (see \cite[Paragraph 1.5.4]{blecher2004operator}). In turn, since $\rC^1_b(X)$ carries its minimal operator space structure, we automatically get  $\|\tilde\mu\|_{cb}\leq 2$, which is equivalent to $\|\mu\|_{cb}\leq 2$.
\end{proof}

We now arrive at our desired application.

\begin{corollary}\label{C:normedspace}
Let  $(\rB(X),\rC^1_b(X),\Delta,G,\alpha)$ be a classical setting, where $\Delta:\rC^1_b(X)\times\rC^1_b(X)\to \rB(X)$ is completely bounded. Then, there is a faithful, $G$-equivariant operator space quantization $\{(Q_\hbar,\pi_\hbar,\alpha^\hbar)\}_{0<\hbar<1}$ such that each $Q_{\hbar}$ is completely boundedly isomorphic to an operator algebra.
\end{corollary}
\begin{proof}
This follows directly from Lemma \ref{L:cbC1} and Theorem \ref{T:genosquant}.
\end{proof}

We close this section by exhibiting a concrete class of completely bounded Hochschild $2$-cocycles $\rC^1_b(X)\times \rC^1_b(X)\to \rB(X)$. Let $\delta_1,\ldots,\delta_r$ be bounded derivations $\rC^1_b(X)\to \rB(X)$, i.e. for each $1\leq k\leq r$ we have
\[
\delta_k(fg)=f\delta_k(g)+\delta_k(f)g, \quad f,g\in \rC^1_b(X).
\]
Necessarily, each $\delta_k$ is completely bounded \cite[Paragraph 1.2.6]{blecher2004operator}. 
Let $\Sigma=[\sigma_{k\ell}]\in \bM_r(\rB(X))$ be an antisymmetric matrix and define $\Delta:\rC^1_b(X)\times \rC^1_b(X)\to \rB(X)$ as
\[
\Delta(f,g)=\sum_{k,\ell=1}^r \sigma_{k\ell}\delta_k(f)\delta_\ell(g)
\]
for every $f,g\in \rC^1_b(X)$. If we define $\delta:\rC^1_b(X)\to \bM_{1,r}(\rB(X))$ to be
\[
\delta(f)=\begin{bmatrix} \delta_1(f)& \cdots &  \delta_r(f)\end{bmatrix},\quad f\in \rC^1_b(X)
\]
then $\Delta(f,g)=\delta(f)\Sigma \delta(g)^T$.
A simple calculation reveals that $\Delta$ is an antisymmetric Hochschild $2$-cocycle. Given $[f_{ij}],[g_{ij}]\in \bM_d(\rC^1_b(X))$, it is readily seen that
\[
\left[\sum_{s=1}^n \Delta(f_{is},g_{sj}) \right]=[\delta(f_{ij}))] (\Sigma\oplus \ldots \oplus \Sigma)[\delta(g_{ij})^T]
\]
so $\Delta$ is completely bounded. The $G$-equivariance of $\Delta$ can be expressed in terms of $\Sigma$ and $\delta$; we shall pursue this detail in Section \ref{S:finiterank}.

Finally, we mention that a bounded derivation can arise as follows. Let $L(X^*,X)$ denote the space of bounded linear operators $X^*\to X$. Let $\Lambda:X\to L(X^*,X)$ be a continuous bounded function such that $\Lambda(x):X^*\to X$ is weak-$*$ continuous for each $x\in X$. We may then define $\delta_\Lambda:\rC^1_b(X)\to \rB(X)$ as
\[
\delta_\Lambda (f)(x)=\Lambda(x)[f'(x)], \quad x\in X, f\in \rC^1_b(X).
\]

\section{Strict quantizations from operator space quantizations}\label{S:strict} 
In this section, we show how the construction leading to Theorem \ref{T:genosquant} can be tweaked to give \emph{strict} quantizations. The proof relies on a finer analysis of the isomorphism given by a theorem of Blecher \cite{blecher1995}. We recount the relevant details here, following the approach found in \cite[Chapter 19]{paulsen2002}.

Let $V$ be an operator space. Let $\Ten$ denote the nonunital tensor algebra of $V$, that is $\Ten =\bigoplus_{n=1}^\infty V^{\otimes n}$, where we are considering here the algebraic direct sum of the algebraic tensor powers. We may naturally view $V$ as a subspace of $\Ten$.  The product on $\Ten$ is defined by setting
\[
st=s\otimes t, \quad \text{ for } s\in V^{\otimes n}, t\in V^{\otimes m}
\]
and extending linearly.  




We now define an operator algebra structure on $\Ten$. Let $\kappa$ be an infinite cardinal larger than the density character of $V$. For each cardinal number $\gamma\leq \kappa$, fix once and for all a Hilbert space $\fH_\gamma$ of dimension $\gamma$, and let $\R_\gamma(V)$ denote the set of unitary equivalence classes $[\phi]$ of completely contractive maps $\phi:V\to B(\fH_\gamma)$. Given such a map $\phi$, it extends to  a unique algebra homomorphism $\pi_\phi:\Ten\to B(\fH_\gamma)$.  
%
%
%
%
Given $d\geq 1$ and $ [x_{ij}]\in \bM_d(\Ten)$, we then put
\[
\|[x_{ij}]\|=\sup\{  \|[\pi_\phi(x_{ij})]\|_{\bM_d(B(\fH_\gamma))}:[\phi]\in \R_\gamma(V), \gamma\leq \kappa\}.
\]
This operator algebra structure will be denoted by $\text{OA}_1(V)$; for additional detail the reader may consult \cite[Chapter 19]{paulsen2002}.  Henceforth, we will often tacitly use the fact that the inclusion $V\to \OA_1(V)$ is completely isometric \cite[Proposition 19.3]{paulsen2002}.

Next, we wish to incorporate group actions into this picture. Let $G$ be a topological group and let $\alpha:G\to \Aut(V)$ be a continuous  group action by completely isometric isomorphisms. We recall that continuity here means that, for each $x\in V$, the map 
\[
g\mapsto \alpha_g(x)
\]
is continuous from $G$ to $V$.  For each $g\in G$, let $\tau_g:\Ten\to \Ten$ be the unique homomorphism extending $ \alpha_g$. By uniqueness, it is readily seen that $g\mapsto \tau_g$ is an action of $G$ on $\Ten$ by algebraic isomorphisms. 

\begin{lemma}\label{L:tauaction}
The map $\tau:G\to \Aut(\OA_1(V))$ is a continuous action by completely isometric isomorphisms.
\end{lemma}
\begin{proof}
Let $g\in G$, $d\geq 1$ and  $[x_{ij}]\in \bM_d(\Ten)$. Since $\alpha_g$ is completely isometric on $V$, it follows that for every $\gamma\leq \kappa$ we have
\[
\R_\gamma(V)=\{[\phi\circ \alpha_{g}]:[\phi]\in \R_\gamma(V)\}.
\] 
Moreover, by uniqueness we have $\pi_{\phi\circ \alpha_g}=\pi_{\phi}\circ \tau_g$ for every $[\phi]\in \R_\gamma(V)$,
whence
\begin{align*}
\|[ \tau_g(x_{ij})]\|&=\sup\{ \|[\pi_\phi(\tau_g(x_{ij}))] \|:[\phi]\in \R_\gamma(V),\gamma\leq \kappa\}\\
&=\sup\{ \|[\pi_{\phi\circ \alpha_g}(x_{ij})] \|:[\phi]\in \R_\gamma(V),\gamma\leq \kappa\}\\
&=\sup\{ \|[\pi_{\phi}(x_{ij})] \|:[\phi]\in \R_\gamma(V),\gamma\leq \kappa\}=\|[x_{ij}]\|
\end{align*}
and thus $\tau_g$ is completely isometric on $\OA_1(V)$. Finally, the continuity of the action $\tau$  follows from fact that $\alpha$ is a continuous action  of $G$ on $V$, and the fact that $V$ generates $\Ten$ as an algebra.
\end{proof}

We now arrive at our  main technical tool, which complements and sharpens \cite[Theorem 2.2]{blecher1995} in the context of deformations of operator algebras.

\begin{theorem}\label{T:Blecher}
Let $(C,E,\Delta,G,\alpha)$ be a classical setting. Assume that the multiplication map on $E$ has completely bounded norm at most $K>0$ and that $\Delta:E\times E\to C$ is completely bounded. Fix $\gamma>0$. Then, for each real $\nu$ satisfying
$
2+K+\frac{\gamma}{\nu}\|\Delta\|_{cb}\leq  \sqrt{\nu},
$
there are an operator algebra $B_\nu$, a continuous action $\beta^\nu:G\to \Aut(B_\nu)$ by completely isometric isomorphisms, and a $G$-equivariant algebra isomorphism $\Phi_\nu:B_\nu\to \Def(C,E,\Delta,\gamma,\nu)$ satisfying  $\|\Phi_\nu^{-1}\|_{cb}\leq 1$ and
$
\|\Phi_\nu\|_{cb}\leq \frac{\sqrt{\nu}}{\sqrt{\nu}-1}.
$
Moreover, for every  $f\in A$ and $a\in C$, the function
\[
\nu\mapsto \|\Phi^{-1}_\nu(f,a)\|
\]
is increasing and  we have
\[
\lim_{\nu\to \infty}\|\Phi^{-1}_\nu(\nu^{-r} f,a)\|=\|a\|_C
\]
for every $r>1$.
\end{theorem}
\begin{proof}
Throughout the proof, we write $P_\gamma$ for the algebra $(A\times C,*_\gamma)$, and  $D_\nu=\Def(C,E,\Delta,\gamma,\nu)$. In other words, $D_\nu$ is simply the algebra $P_\gamma$ equipped with the operator space structure $\|\cdot \|_{E,\nu}$. 
We proceed along the same lines as the proof of \cite[Theorem 19.5]{paulsen2002}. Let $\Ten$ denote the nonunital tensor algebra of $P_\gamma$.
Let $\pi:\Ten \to P_\gamma$ denote the unique surjective homomorphism extending the identity map $P_\gamma\to P_\gamma$, and let $J=\ker \pi$. By Proposition \ref{P:cbmult}, we see that the multiplication map on $D_\nu$ has completely bounded norm at most 
\[
\frac{1}{\nu}(2+K+\frac{\gamma}{\nu}\|\Delta\|_{cb})\leq \frac{1}{\sqrt{\nu}}
\]
where the inequality is a consequence of our choice of $\nu$. Another consequence of this choice is that $\nu>4$.  
Arguing as in the proof of \cite[Theorem 19.5]{paulsen2002}, 
we find that $\pi$  defines a completely bounded map $\pi_\nu: \OA_1(D_\nu)\to D_\nu$ with
\[
 \|\pi_\nu\|_{cb}\leq \sum_{n=0}^\infty \nu^{-n/2}=\frac{\sqrt{\nu}}{\sqrt{\nu}-1}.
\]
In particular, $J$ is a closed two-sided ideal in $\OA_1(D_\nu)$, so the quotient $B_\nu=\OA_1(D_\nu)/J$ is an operator algebra.  
Moreover, $\pi_\nu$ induces an algebra isomorphism $\Phi_\nu:B_\nu\to D_\nu$ satisfying  
  \[
   \|\Phi_\nu\|_{cb}\leq \frac{\sqrt{\nu}}{\sqrt{\nu}-1}
  \]
  and
  \begin{equation}\label{Eq:Phi}
  \Phi_\nu\circ q_\nu=\pi_\nu
  \end{equation}
 where $q_\nu:\OA_1(D_\nu)\to B_\nu$ is the quotient map.
Given $[x_{ij}]\in \bM_d(D_\nu)$ we have
 \[
 \|(\Phi_\nu^{-1})^{(d)}([x_{ij}])\|=\|[x_{ij}+J]\| \leq \|[x_{ij}]\|_{OA_1(D_\nu)}=\|[x_{ij}]\|.
 \]
Therefore $\|\Phi_\nu^{-1}\|_{cb}\leq 1$.
 
Next, let $\alpha^\nu:G\to \Aut(D_\nu)$ be the action defined from $\alpha$ as in \eqref{Eq:hatalpha}. Let $\tau^\nu:G\to \Aut(\OA_1(D_\nu))$ be the corresponding action as defined before Lemma \ref{L:tauaction}.
For $f\in A,a\in C$ and $\xi\in G$,  we see that
\begin{align*}
(\pi_\nu\circ \tau^\nu_\xi)(f,a)=\pi_\nu(\alpha_\xi(f),\alpha_\xi(a))=(\alpha_\xi(f),\alpha_\xi(a))=(\alpha^\nu_\xi\circ \pi_\nu)(f,a)
\end{align*}
so 
\begin{equation}\label{Eq:piinv}
\alpha^\nu_\xi\circ \pi_\nu=\pi_\nu\circ \tau^\nu_\xi.
\end{equation}
It follows that $\tau^\nu_\xi (J)\subset J$ for each $\xi\in G$, so in fact $\tau^\nu_\xi (J)=J$ for each $\xi\in G$. Therefore, there is an algebra isomorphism $\beta^\nu_\xi:B_\nu\to B_\nu$ satisfying
\begin{equation}\label{Eq:beta}
\beta^\nu_\xi \circ q_\nu=q_\nu\circ \tau^\nu_\xi,\quad \xi\in G.
\end{equation}
 For $d\geq 1$ and $[x_{ij}]\in \bM_d(\OA_1(D_\nu))$, using that $\tau^\nu_\xi(J)=J$ and that $\tau^\nu_\xi$ is completely isometric, we see that
\begin{align*}
\|[(\beta^\nu_\xi\circ q_\nu)(x_{ij})]\|=\|[\tau^\nu_\xi(x_{ij})+J]\|=\|[x_{ij}+J]\|
\end{align*}
whence $\beta^\nu_\xi$ is completely isometric as well. Since $\tau^\nu$ is continuous, so is the action $\beta^\nu:G\to \Aut(B_\nu)$. Using \eqref{Eq:Phi},\eqref{Eq:piinv} and \eqref{Eq:beta}  we find
\begin{align*}
\alpha^\nu_\xi\circ \Phi_\nu\circ q_\nu=\alpha^\nu_\xi\circ \pi_\nu=\pi_\nu\circ \tau^{\nu}_\xi=\Phi_\nu\circ q_\nu\circ \tau^\nu_\xi=\Phi_\nu\circ \beta^\nu_\xi\circ q_\nu
\end{align*}
so  $\alpha^\nu_\xi\circ \Phi_\nu=\Phi_\nu\circ \beta^\nu_\xi$ for every $\xi\in G$. We infer that $\Phi_\nu$ is $G$-equivariant as desired.

Finally,  let $\nu_1>\nu_2$ be positive numbers such that $
2+K+\frac{\gamma}{\nu_2}\|\Delta\|_{cb}\leq  \sqrt{\nu_2}
$. The inclusion map $D_{\nu_1}\to D_{\nu_2}\subset \OA_1(D_{\nu_2})$ is  completely contractive, so by definition of the operator algebra structure $\OA_1(D_{\nu_1})$, it follows immediately that the inclusion $\OA_1(D_{\nu_1})\to \OA_1(D_{\nu_2})$ is completely contractive, since it is the unique homomorphism extending the initial inclusion.  Consequently, for $f\in A$ and $a\in C$,  we see that
\begin{align*}
\|\Phi_{\nu_2}^{-1}(f,a)\|&=\inf\{ \|(f,a)+x\|_{\OA_1(D_{\nu_2})}:x\in J\}\\\
&\leq \inf\{ \|(f,a)+x\|_{\OA_1(D_{\nu_1})}:x\in J\}=\|\Phi_{\nu_1}^{-1}(f,a)\|
\end{align*}
so the function
\[
\nu\mapsto \|\Phi^{-1}_\nu(f,a)\|
\]
is increasing. For $r>1$ and  $\nu$ satisfying 
$
2K+\frac{\gamma}{\nu}\|\Delta\|_{cb}\leq  \sqrt{\nu},
$
we have
\begin{align*}
\frac{1}{ \|\Phi_\nu\|} \|(\nu^{-r}f,a)\|_{E,\nu}\leq \|\Phi^{-1}_\nu(\nu^{-r}f,a)\|\leq \|\Phi^{-1}_\nu\| \|(\nu^{-r}f,a)\|_{E,\nu}
\end{align*}
so by the previously established estimates on $\|\Phi_\nu\|$ and $\|\Phi^{-1}_\nu\|$  we obtain
\[
\frac{\sqrt{\nu}-1}{\sqrt{\nu}} \max\{ \nu^{1-r}\|f\|_E,\|a\|_C\}\leq  \|\Phi^{-1}_\nu(\nu^{-r}f,a)\|\leq\max\{ \nu^{1-r}\|f\|_E,\|a\|_C\}.
\]
Consequently,
\[
\lim_{\nu\to\infty} \|\Phi^{-1}_\nu(\nu^{-r}f,a)\|=\|a\|_C.
\]
\end{proof}

We can now state the main result of this section.

\begin{corollary}\label{C:strictcb}
Let $(C,E,\Delta,G,\alpha)$ be a classical setting, with $E$ norm separable.  Assume that the multiplication map on $E$ is  completely bounded and  that $\Delta:E\times E\to C$ is completely bounded. Then, there are $\delta>0$, a countable set $S\subset (0,\delta)$ and a faithful, $G$-equivariant strict quantization $\{(Q_{\hbar},\pi_\hbar,\beta^\hbar)\}_{\hbar\in (0,\delta)\setminus S}$.
\end{corollary}
\begin{proof}
Let $K>0$ denote the completely bounded norm of the multiplication map on $E$.
Let $\delta>0$ be small enough so that for every $0<\hbar<\delta$ we have
\[
2+K+\frac{\hbar^{1/3}}{2}\|\Delta\|_{cb}\leq \hbar^{-1/6}.
\]
Let $\lambda:C\to A$ be a linear map such that $\lambda|_A=\id$.
For each $0<\hbar<\delta$, let $D_\hbar=\Def(C,E,\Delta,1/2,\hbar^{-1/3})$ and let $\theta_{\hbar}:C\to D_\hbar$ be defined as
\[
\theta_\hbar(a)=(\hbar^{1/2}\lambda(a),a), \quad a\in C.
\]
By Theorem \ref{T:Blecher} applied with $\nu=\hbar^{-1/3}$, there are an operator algebra $Q_\hbar$, a continuous action $\beta^\hbar:G\to \Aut(Q_{\hbar})$ by completely isometric isomorphisms and a $G$-equivariant algebra isomorphism $\Phi_{\hbar}:Q_{\hbar}\to D_\hbar$ satisfying $\|\Phi_{\hbar}^{-1}\|_{cb}\leq 1$ and $\|\Phi_\hbar\|_{cb}\leq \frac{\hbar^{-1/6}}{\hbar^{-1/6}-1}$. Moreover, for each $f\in A$ and $a\in C$, the function
\[
\hbar\mapsto \|\Phi^{-1}_\hbar(f,a)\|, \quad 0<\hbar<\delta
\]
is decreasing and we have
\begin{equation}\label{Eq:limPhi}
\lim_{\hbar\to 0}\|\Phi^{-1}_\hbar( \hbar^{1/2}f,a)\|=\|a\_C|.
\end{equation}
Let $X\subset E$ be a countable norm-dense subset. Correspondingly, there is a countable set $S\subset (0,\delta)$ such that the decreasing function
\[
\hbar\mapsto \|\Phi^{-1}_\hbar(f,g)\|, \quad \hbar\in (0,\delta)\setminus S
\]
is continuous for each $f,g\in X$. 

Given arbitrary elements $f,g\in A$, choose sequences $(f_n),(g_n)$ in $X$ such that $(f_n)$ converges to $f$ and $(g_n)$ converges to $g$ in the norm of $E$. Since the inclusion $E\to C$ is completely contractive, this implies that $(g_n)$ converges to $g$ in the norm of $C$ as well.  Fix $\hbar_0\in (0,\delta)\setminus S$.
For each $n\geq 1$ and $\hbar\in(0,\delta)\setminus S$ with $\hbar\geq \hbar_0$, we see that
\begin{align*}
| \|\Phi_{\hbar}^{-1}(f,g)\|- \|\Phi_{\hbar}^{-1}(f_n,g_n)\||&\leq \|\Phi_{\hbar}^{-1}\| \|(f_n,g_n)-(f,g)\|_{E,\hbar^{-1/3}}\\
&\leq  \|(f_n,g_n)-(f,g)\|_{E,\hbar^{-1/3}}\\
&=\max\{ \hbar^{-1/3}\|f_n-f\|_E,\|g_n-g\|_C\}\\
&\leq  \hbar_0^{-1/3} \max\{ \|f_n-f\|_E,\|g_n-g\|_C\}.
\end{align*}
This implies that the function
\[
\hbar\mapsto \|\Phi^{-1}_\hbar(f,g)\|, \quad \hbar\in [\hbar_0,\delta)\setminus S
\]
is continuous, since it is the uniform limit of the sequence of continuous functions
\[
\hbar\mapsto \|\Phi^{-1}_\hbar(f_n,g_n)\|, \quad \hbar\in [\hbar_0,\delta)\setminus S.
\]
Because $\hbar_0$ was arbitrary in $(0,\delta)\setminus S$, we conclude that  the function
\begin{equation}\label{Eq:contPhi}
\hbar\mapsto \|\Phi^{-1}_\hbar(f,g)\|, \quad \hbar\in (0,\delta)\setminus S
\end{equation}
is continuous.

For each $\hbar\in (0,\delta)\setminus S$, put $\pi_\hbar=\Phi_\hbar^{-1}\circ\theta_\hbar:C\to Q_\hbar$. 
Let us verify that $\{(Q_{\hbar}, \pi_\hbar,\beta^\hbar)\}_{\hbar\in (0,\delta)\setminus S}$ is the desired strict quantization.
It is clear that each $\pi_\hbar$ is injective and $G$-equivariant on $A$, since the same is true for $\theta_\hbar$ and $\Phi_\hbar^{-1}$.
For $f\in A$ and $\hbar\in (0,\delta)\setminus S$, we see that 
\[
\pi_{\hbar}(f)=\Phi^{-1}_{\hbar}(\hbar^{1/2}f,f).
\]
In particular, we have
\[
\lim_{\hbar\to 0}  \|\pi_{\hbar}(f)\|=\|f\|_C
\]
by \eqref{Eq:limPhi}.
For $\hbar_1,\hbar_2\in (0,\delta)\setminus S$ we find
\begin{align*}
&\|\pi_{\hbar_1}(f)\|-\|\pi_{\hbar_2}(f)\|= \|\Phi^{-1}_{\hbar_1}(\hbar_1^{1/2}f,f)\|-\|\Phi^{-1}_{\hbar_2}(\hbar_2^{1/2}f,f)\|\\
&\leq  \|\Phi^{-1}_{\hbar_1}((\hbar_1^{1/2}-\hbar_2^{1/2})f,0)\|+\|\Phi^{-1}_{\hbar_1}(\hbar_2^{1/2}f,f)\|-\|\Phi^{-1}_{\hbar_2}(\hbar_2^{1/2}f,f)\|\\
&\leq \hbar_1^{-1/3}|\hbar_1^{1/2}-\hbar_2^{1/2}|\|f\|_E+\|\Phi^{-1}_{\hbar_1}(\hbar_2^{1/2}f,f)\|-\|\Phi^{-1}_{\hbar_2}(\hbar_2^{1/2}f,f)\|
\end{align*}
so by symmetry
\begin{align*}
|\|\pi_{\hbar_1}(f)\|-\|\pi_{\hbar_2}(f)\||&\leq \max\{\hbar_1^{-1/3},\hbar_2^{-1/3}\} |\hbar_1^{1/2}-\hbar_2^{1/2}|\|f\|_E\\
&+|\|\Phi^{-1}_{\hbar_1}(\hbar_2^{1/2}f,f)\|-\|\Phi^{-1}_{\hbar_2}(\hbar_2^{1/2}f,f)\||.
\end{align*}
By the continuity condition \eqref{Eq:contPhi}, letting $\hbar_1\to \hbar_2$ in $(0,\delta)\setminus S$ we find
\[
\|\pi_{\hbar_1}(f)\|\to \|\pi_{\hbar_2}(f)\|
\]
so
the function
\[
\hbar\mapsto  \|\pi_{\hbar}(f)\|, \quad  \hbar\in (0,\delta)\setminus S
\]
is continuous as well.
Finally, for $f,g\in A$ we find by Lemma \ref{L:algformula} that 
\begin{align*}
\left \| \frac{1}{i\hbar}[\pi_{\hbar}(f),\pi_\hbar(g)]-\pi_{\hbar}(\Delta(f,g))\right\|&\leq \|\Phi^{-1}_\hbar\|_{cb}\left \| \frac{1}{i\hbar}[\theta_{\hbar}(f),\theta_\hbar(g)]-\theta_{\hbar}(\Delta(f,g))\right\|\\
&\leq \left\| \left(-\hbar^{1/2}\lambda(\Delta(f,g)),0\right)\right\|_{E,\hbar^{-1/3}}\\
&=\hbar^{1/2-1/3}\|\lambda(\Delta(f,g))\|_E
\end{align*}
so
\[
\lim_{\hbar\to 0}\left \| \frac{1}{i\hbar}[\pi_{\hbar}(f),\pi_\hbar(g)]-\pi_{\hbar}(\Delta(f,g))\right\|=0
\]
and Dirac's condition holds.
\end{proof}
We remark that the previous result replaces the operator space quantization of Theorem \ref{T:genosquant} by strict quantizations, at the expense of von Neumann's condition. Moreover, the range for the parameter $\hbar$ is now disconnected; see \cite{hawkins2008} for additional information on the significance of this last point. 
The separability requirement on $E$ is an artefact of our method of proof.
As of this writing, we do not know whether there are genuine obstructions to remedying these suboptimal features.

\section{Strict quantizations: cocycles with finite differential rank}\label{S:finiterank}  
While Corollary \ref{C:strictcb} has the benefit of producing strict quantizations, the constructions therein involving the operator algebras $\OA_1$ are rather abstract.  In this section, we turn our attention to a restricted class of cocycles, and show how the deformation approach of Theorem \ref{T:genosquant} can be adapted to produce more concrete strict quantizations.

\subsection{Finite differential rank and $G$-equivariance}
Let $(C,E,\Delta,G,\alpha)$ be a classical setting, with $C$ being unital. Let $r\geq 1$ be an integer. We say that $\Delta$ is of \emph{differential rank} at most $r$ if there are an antisymmetric matrix $\Sigma=[\sigma_{ij}]\in \bM_r(C)$ and derivations $\delta_k:A\to C, 1\leq k\leq r$ such that
\[
  \Delta(f,g)=\sum_{k,\ell=1}^r \sigma_{ij}\delta_k(f)\delta_\ell(g), \quad f,g\in A.
\]
Let $\delta:A\to \bM_{1,r}(C)$ be defined by
\[
  \delta(f)=\begin{bmatrix} \delta_1(f) & \delta_2(f) & \cdots & \delta_r(f) \end{bmatrix}, \quad f\in A.
\]
Then, 
\begin{equation}\label{Eq:Deltafact}
\Delta(f,g)=\delta(f)\Sigma \delta(g)^T, \quad f,g\in A.
\end{equation}
We say that the pair $(\delta,\Sigma)$ is \emph{$G$-equivariant} if there is a continuous group action $x\mapsto \omega_x$ of $G$ by completely isometric linear isomorphisms on $\bM_{1,r}(C)$ satisfying
\begin{equation}\label{Eq:Ginv1}
 \delta(\alpha_x(f))=\omega_x(\delta(f)),
\end{equation}
\begin{equation}\label{Eq:Ginv2}
\omega_x(a u)=\alpha_x(a)\omega_x(u),
\end{equation}
and
\begin{equation}\label{Eq:Ginv3}
\alpha_x(u\Sigma v^T)=\omega_x(u)\Sigma \omega_x(v)^T
\end{equation}
for $x\in G$, $f\in A, a\in C$ and $u,v\in \mathbb{M}_{1,r}(C)$. In particular,  we have that $\Delta$ is $G$-equivariant: for $f,g\in A$ and $x\in G$ we have
\begin{align*}
\Delta(\alpha_x(f),\alpha_x(g))&=\delta(\alpha_x(f))\Sigma \delta(\alpha_x(g))^T=\omega_x(\delta(f))\Sigma \omega_x(\delta(g))^T\\
&=\alpha_x(\delta(f)\Sigma \delta(g)^T)=\alpha_x(\Delta(f,g))
\end{align*}
upon using \eqref{Eq:Ginv1} and \eqref{Eq:Ginv3}.

Next, consider  the elements 
\[
e_1=\begin{bmatrix}
1 & 0 & \cdots &  0 
\end{bmatrix}, \quad \ldots \quad , \quad e_r=\begin{bmatrix}
0 & \cdots & 0 & 1
\end{bmatrix} 
\]
in $\bM_{1,r}(C)$. 
For $x\in G$, we set
\[
\Omega_x=\begin{bmatrix} \omega_x(e_1) \\ \omega_x(e_2)\\ \vdots\\ \omega_x(e_r)\end{bmatrix}\in \bM_r(C).
\]
It follows from the continuity of the action $\omega$ that the function $x\mapsto \Omega_x$ is continuous with respect to the norm of $C$. 
Note that 
\[
\begin{bmatrix}e_1 \\ e_2\\ \vdots\\ e_r\end{bmatrix}=1_r\in \bM_r(C)
\]
so that $\|\Omega_x\|=\|\omega_x^{(r,1)}(1_r)\|=1$ since $\omega_x$ is completely  isometric. 
By \eqref{Eq:Ginv2} , we see that
\begin{align*}
  \omega_x([a_1\cdots a_r])&= \sum_{k=1}^r \omega_x(a_k e_k)=\sum_{k=1}^r \alpha_x(a_k)\omega_x(e_k) 
\end{align*}
whence
\begin{equation}\label{Eq:Ginv4}
  \omega_x([a_1\cdots a_r])=\alpha_x^{(1,r)}([a_1\cdots a_r])\Omega_x
\end{equation}
for $a_1,\ldots,a_r\in C$ and $x\in G$. For $y\in G$ and $1\leq k\leq r$, write
\[
\omega_y(e_k)=[b_{k1} \cdots b_{kr}]
\]
for $b_{k\ell }\in C$. It follows that $[b_{k\ell}]=\Omega_y$ and using \eqref{Eq:Ginv4} we find
\[
\Omega_{xy}=\begin{bmatrix} \omega_x(\omega_y(e_1))\\ \vdots  \\\omega_x(\omega_y(e_r)) \end{bmatrix}=\alpha_x^{(r)}(\Omega_y)\Omega_x.
\]
On the other hand, denoting the unit element of $G$ by $e$, we clearly have that $\Omega_e=1_r$, so the previous equation implies
\[
1_r=\alpha_x^{(r)}(\Omega_{x^{-1}})\Omega_x, \quad x\in G.
\]
Since $\alpha_x$ is completely isometric and each $\Omega_x$ was observed above to be a contraction, we conclude that each $\Omega_x$ is in fact an isometry. Because $C$ is a commutative $\rC^*$-algebra, we find that $\Omega_x$ is unitary in $\bM_r(C)$.  Upon applying \eqref{Eq:Ginv3} with $u=e_k $ and $v=e_\ell$, we find that $\alpha_x(\sigma_{k\ell})$ coincide with the $(k,\ell)$ entry of $\Omega_x \Sigma \Omega_x^T$, so 
\begin{equation}\label{Eq:Ginv5}
\alpha_x^{(r)}(\Sigma)=\Omega_x \Sigma \Omega_x^T.
\end{equation}
We can now define an action $\alpha^\Omega:G\to \Aut(\bM_{2+r}(C))$ as 
\[
\alpha^\Omega_x(S)=(1\oplus \Omega_x\oplus 1)^* \alpha_x^{(2+r)}(S) (1\oplus \Omega_x\oplus 1)
\]
for $x\in G$ and $S\in \bM_{2+r}(C)$. Clearly, each $\alpha_x^\Omega$ is a completely isometric automorphism of $\bM_{2+r}(C)$. Moreover, the functions
\[
x\mapsto \Omega_x,\quad x\mapsto \alpha_x^{(2+r)}(S)
\]
are continuous with respect to the norm of $C$ for each $S\in \bM_{2+r}(C)$, so that $\alpha^\Omega$ is a continuous action. 

\subsection{Strict quantizations}
We can now prove the main technical tool that we require.

\begin{lemma}\label{L:rho}
Let $(C,E,\Delta,G,\alpha)$ be a classical setting and $(\delta,\Sigma)$ be $G$-equivariant as above. Assume that $\delta_k:E\to C$ is bounded for each $1\leq k\leq r$ and put $R=\sum_{k=1}^r \|\delta_k\|$. Define $\rho:\Def(C,E,\Delta,\gamma,\nu)\to \bM_{2+r}(C)$ by
\[
\rho(f,a)=\begin{bmatrix}
f & \sqrt{\gamma} \delta(f) & a\\
0 & f\otimes 1_r & i\sqrt{\gamma} \Sigma\delta(f)^T\\
0 & 0 & f
\end{bmatrix}
\]
for each $f\in A$ and $a\in C$. Then, $\rho$ is a homomorphism that  is $G$-equivariant, in the sense that
$
\alpha_x^\Omega\circ \rho=\rho \circ \widehat\alpha_x
$
for each $x\in G$. Moreover, 
\[
\|\rho\|\leq  (1+\nu^{-1}\sqrt{\gamma}R(1+\|\Sigma\|_{\bM_r(C)})).
\]
\end{lemma}
\begin{proof}
For $f\in A$, note that
\[
\|\delta(f)\|_{\bM_{1,r}(C)}\leq R \|f\|_E \qand \|\delta(f)^T\|_{\bM_{r,1}(C)}\leq R\|f\|_E.
\]
Thus, for $f\in A$ and $a\in C$,  standard estimates show that
\begin{align*}
\|\rho(f,a)\|& \leq \|f\|_C+\sqrt{\gamma}R(1+\|\Sigma\|_{\bM_r(C)}) \|f\|_E+\|a\|_C\\\
&\leq (1+\sqrt{\gamma}R(1+\|\Sigma\|_{\bM_r(C)}))\|f\|_E+\|a\|_C\\
&\leq (1+\nu^{-1}(1+\sqrt{\gamma}R(1+\|\Sigma\|_{\bM_r(C)})))\|(f,a)\|_{E,\nu}.
\end{align*}
since the inclusion $E\to C$ is contractive. Next, since each $\delta_k$ is a derivation and $C$ is commutative, we have 
\[
  f\delta(g)+\delta(f)(g\otimes 1_r)=f\delta(g)+g\delta(f)=\delta(fg) 
\]
for every $f,g\in A$. 
For $f,g\in A$ and $a,b\in C$, by invoking \eqref{Eq:Deltafact} we obtain
\begin{align*}
\rho(f,a)\rho(g,b)&=\begin{bmatrix}
f & \sqrt{\gamma} \delta(f) & a\\
0 & f\otimes 1_r &i\sqrt{\gamma}\Sigma\delta(f)^T\\
0 & 0 & f
\end{bmatrix}\begin{bmatrix}
g & \sqrt{\gamma}\delta(g) & b\\
0 & g\otimes 1_r & i\sqrt{\gamma} \Sigma\delta(g)^T\\
0 & 0 & g
\end{bmatrix}\\
&=\begin{bmatrix}
fg & \sqrt{\gamma}(f\delta(g)+\delta(f)(g\otimes 1_r)) & fb+ag+i\gamma \delta(f)\Sigma\delta(g)^T\\
0 & fg\otimes 1_r & i\sqrt{\gamma}\Sigma((f\otimes 1_r)\delta(g)^T+\delta(f)^Tg)\\
0 & 0 & fg
\end{bmatrix}\\
&=\begin{bmatrix}
fg & \sqrt{\gamma}\delta(fg) & fb+ag+i\gamma \Delta(f,g)\\
0 & fg\otimes 1_r & i\sqrt{\gamma}\Sigma\delta(fg)^T\\
0 & 0 & fg
\end{bmatrix}\\
&=\rho((f,a)*_\gamma(g,b))
\end{align*}
so that $\rho$ is a homomorphism. 
Finally, for $x\in G$ we find, using \eqref{Eq:Ginv1},\eqref{Eq:Ginv4} and \eqref{Eq:Ginv5}, that
\begin{align*}
(\rho\circ\widehat\alpha_x)(f,a)&=\rho(\alpha_x(f),\alpha_x(a))\\
&=\begin{bmatrix}
\alpha_x(f)& \sqrt{\gamma} \delta(\alpha_x(f)) & \alpha_x(a)\\
0 & \alpha_x^{(r)}( f\otimes 1_r) &i\sqrt{\gamma}\Sigma\delta(\alpha_x(f))^T\\
0 & 0 & \alpha_x(f)
\end{bmatrix}\\
&=\begin{bmatrix}
\alpha_x(f)& \sqrt{\gamma} \omega_x(\delta(f)) & \alpha_x(a)\\
0 & \alpha_x^{(r)}( f\otimes 1_r) &i\sqrt{\gamma}\Sigma\omega_x(\delta(f))^T\\
0 & 0 & \alpha_x(f)
\end{bmatrix}\\
&=\begin{bmatrix}
\alpha_x(f)& \sqrt{\gamma} \alpha_x^{(1,r)}(\delta(f))\Omega_x & \alpha_x(a)\\
0 & \alpha_x^{(r)}( f\otimes 1_r) &i\sqrt{\gamma}\Sigma\Omega_x^T (\alpha_x^{(1,r)}(\delta(f)))^T\\
0 & 0 & \alpha_x(f)
\end{bmatrix}\\
&=\begin{bmatrix}
\alpha_x(f)& \sqrt{\gamma} \alpha_x^{(1,r)}(\delta(f))\Omega_x & \alpha_x(a)\\
0 & \alpha_x^{(r)}( f\otimes 1_r) &i\sqrt{\gamma}\Omega_x^*\alpha_x^{(r,1)}(\Sigma \delta(f)^T)\\
0 & 0 & \alpha_x(f)
\end{bmatrix}\\
&=(\alpha_x^\Omega\circ \rho)(f,a)
\end{align*}
so indeed $\rho$ is $G$-equivariant. 
\end{proof}

We now arrive at the main result of this section.

\begin{theorem}\label{T:strictquantalg}
Let $(C,E,\Delta,G,\alpha)$ be a classical setting. Assume that $\Delta$ has differential rank at most $r$ with an associated $G$-equivariant  pair $(\delta,\Sigma)$ for which each  $\delta_k:E\to C$ is bounded. Then, there is a faithful, $G$-equivariant strict  quantization $\{(\bM_{2+r}(C),\pi_\hbar,\alpha^\Omega)\}_{0<\hbar<1}$.
\end{theorem}
\begin{proof} 
Let $\lambda:C\to A$ be a linear map such that $\lambda|_A=\id$.
Given $0<\hbar<1$, let $\theta_\hbar:C\to \Def(C,E,\Delta,1/2,1)$ be defined as
\[
\theta_\hbar (a)=(\sqrt{\hbar} \lambda(a),a),\quad a\in C.
\]
Let $\rho:\Def(C,E,\Delta,1/2,1)\to \bM_{r+2}(C)$ be the map defined previously. Define $\pi_\hbar=\rho\circ \theta_\hbar:C\to \bM_{r+2}(C)$ which is clearly injective. By  Lemma \ref{L:rho}, we see that $\pi_\hbar|_A$ is $G$-equivariant. For $f\in A$ we see that the map
\[
\hbar\mapsto \theta_\hbar(f)=(\sqrt{\hbar}f,f),\quad 0<\hbar<1
\]
is continuous.  In turn, we know that $\rho$ is continuous by Lemma \ref{L:rho}, so that the function
\[
\hbar\mapsto \|\pi_\hbar(f)\|,\quad 0<\hbar<1
\]
is continuous and satisfies
\[
\lim_{\hbar \to 0} \|\pi_\hbar(f)\|=\|\rho(0,f)\|=\|f\|_C.
\]
Finally, for $f,g\in A$ and $0<\hbar<1$, using that $\rho$ is a bounded homomorphism  and  Lemma \ref{L:algformula}, we obtain
\begin{align*}
\left\| \frac{1}{i\hbar}[\pi_\hbar(f),\pi_\hbar(g)]-\pi_\hbar(\Delta(f,g))\right\|&=\left\| \rho\left(\frac{1}{i\hbar}[\theta_\hbar(f),\theta_\hbar(g)]-\theta_\hbar(\Delta(f,g))\right)\right\|\\
&\leq \|\rho\| \left\|\left( -\sqrt{\hbar} \lambda(\Delta(f,g)),0\right) \right\|_{E,1}\\
&=\|\rho\| \sqrt{\hbar} \|\lambda(\Delta(f,g))\|_{E}
\end{align*}
whence
\[
\lim_{\hbar \to 0}\left\| \frac{1}{i\hbar}[\pi_\hbar(f),\pi_\hbar(g)]-\pi_\hbar(\Delta(f,g))\right\|=0.
\]
\end{proof}

We do not know if the strict quantization above can be chosen to satisfy von Neumann's condition. The exact technical obstacle we face is related to the choice of the parameters $\eps, \gamma, \nu$ in Lemma \ref{L:algformula}. Due to the dependence on $1/\nu$ of $\|\rho\|$ provided by Lemma \ref{L:rho}, to control the behaviour of  $\rho$ as  $\hbar\to 0$, we require that $\nu$ stay bounded away from $0$; in the proof above we chose $\nu=1$. In turn, Lemma \ref{L:algformula} then implies that in order for Dirac's condition to hold  we need $\eps\to 0$  as $\hbar \to 0$, while for von Neumann's condition to hold we need $\eps\to 1/2$. Plainly both conditions cannot be met simultaneously in our current argument.

\subsection{Application: parallelizable manifolds}\label{SS:poisson} 
We close this section with an application to parallelizable manifolds equipped with an almost Poisson structure. Our objective is to  give a new proof of  the existence of strict quantizations in this context, as an illustration of our deformation techniques. It is likely that a similar argument can be implemented with no parallelizability condition; indeed, the result itself is already known to hold in this greater generality \cite[Theorem 1.2]{li2005}. Nevertheless, this more structured setting provides a good illustration of our methods.

Let us fix some notation and recall the relevant  standard differential geometric constructions.
Let $M$ be a smooth manifold of finite dimension $n$ equipped with a Riemannian metric. In particular, $M$ is a metric space. For every point $p\in M$, the tangent space $T_pM$  is an $n$-dimensional Hilbert space. Recall that $T_pM$ consists of all linear maps $\xi: \rC^\infty(M)\to \bC$ that are derivations at $p$, in the sense that
\[
\xi(fg)=f(p)\xi(g)+g(p)\xi(f), \quad f,g\in \rC^\infty(M).
\]
The  cotangent space $T^*_pM$ is simply the dual space of $T_pM$. We will assume that $M$ is \emph{parallelizable}, in the sense that it admits a smooth global frame $\Xi=\{\xi_1,\ldots,\xi_n\}$, i.e. smooth vector fields $\xi_1,\ldots,\xi_n:M\to TM$ with the property that $\{\xi_1(p),\ldots,\xi_n(p)\}$ is an orthonormal basis of $T_pM $ for each $p\in M$. 

Let $\rB(M)$ denote the $\rC^*$-algebra of bounded continuous functions on $M$, equipped with the supremum norm. Let  $\rC_0(M)\subset \rB(M)$ denote the $\rC^*$-subalgebra of continuous functions on $M$ vanishing at infinity, and let $C=\rC_0(M)+\bC 1$. 
Given a smooth function $f:M\to\bC$, recall that $df:M\to T^*M$ is a section of the cotangent bundle, defined as
\[
d_pf[\xi]=\xi(f), \quad \xi\in T_p(M)
\]
for each $p\in M$.
Let $\rD(M)\subset C$ denote the $*$-subalgebra of compactly supported smooth  functions.
We define a  norm on $\rD(M)$ by setting
\[
\sup_{p\in M} \max\{|f(p)|,\|d_pf\|_{T_p^*M}\}
\]
for each $f\in \rD(M)$. Let $E$ denote the corresponding minimal operator space structure on $\rD(M)$ \cite[Paragraph 1.2.21]{blecher2004operator}.

For $1\leq i\leq n$, define a derivation $\delta_i$ on $\rD(M)$ as
\[
\delta_i[f](p)=\xi_i(p)[f], \quad p\in M, f\in \rD(M).
\]
Equivalently, $\delta_i[f](p)=d_p f[\xi_i(p)]$, which implies $\delta_i(\rD(M))\subset \rD(M)$ and
\[
\|\delta_i(f)\|\leq  \|f\|_E, \quad f\in \rD(M)
\]
so $\delta_i:E\to C$ is a bounded derivation.
Define $\delta:\rD(M)\to \bM_{1,n}(C)$ as
\[
\delta(f)=\begin{bmatrix} \delta_1(f) & \cdots & \delta_n(f) \end{bmatrix}
\]
for $f\in \rD(M)$. 
Fix an antisymmetric matrix $\Sigma=[\sigma_{ij}]\in \bM_n(C)$ and define a continuous  section $\Lambda:M\to TM\wedge TM$ as
\[
\Lambda_p=\sum_{1\leq i<j\leq n} \sigma_{ij}(p)\xi_i(p)\wedge \xi_j(p), \quad p\in M.
\]
This is called an  \emph{almost Poisson structure} in \cite{li2005}. 
For $f,g\in \rD(M)$, we define $\Delta_\Sigma(f,g):M\to\bC$ as
\[
\Delta_\Sigma(f,g)(p)=(d_pf\wedge d_pg)[\Lambda_p], \quad p\in M.
\]
In other words,
\[
\Delta_\Sigma(f,g)=\sum_{1\leq i<j\leq n} \sigma_{ij}\delta_i(f)\delta_j(g)=\delta(f)\Sigma \delta(g)^T, \quad f,g\in \rD(M).
\]
This gives an antisymmetric bilinear map $\Delta_\Sigma:\rD(M)\times \rD(M)\to C$. The Leibniz rule readily implies that $\Delta_\Sigma$ is a Hochschild $2$-cocycle.

Let  $G$ be a topological group and let $\text{Diffeo}(M)$ denote the group of diffeomorphisms of $M$, equipped with the topology of uniform convergence on compact subsets of $M$. Let $\eta:G\to \text{Diffeo}(M)$ be a continuous homomorphism. Define $\alpha^\eta:G\to \Aut(C)$ via
\[
\alpha^\eta_x(f)=f\circ \eta_x^{-1}\quad f\in C,x\in G.
\]
A routine argument reveals that $\alpha^\eta$ is a continuous action by completely isometric isomorphisms of $C$.
For $x\in G$, taking the differential of the diffeomorphism $\eta_x:M\to M$ yields, for every $p\in M$, a linear map $d_p \eta_x:T_p M\to T_{\eta_x(p)}M$ defined as
\begin{equation}\label{Eq:diffdef}
(d_p \eta_x)(\zeta)[f]=\zeta[f\circ \eta_x], \quad \zeta\in T_p(M), f\in \rC^\infty(M).
\end{equation}
Let $\Theta_x(p)=[\theta_x^{(i,j)}(p)]\in \bM_n$ denote the matrix of the linear map $d_p \eta_x:T_pM \to T_{\eta_x(p)}M$  with respect to the orthonormal bases $\{\xi_1(p),\ldots,\xi_n(p)\}$ and \\
$\{\xi_1(\eta_x(p)),\ldots,\xi_n(\eta_x(p))\}$ of $T_p M$ and $T_{\eta_x(p)}M$, i.e.
\[
\theta_x^{(i,j)}(p)=\langle  d_p \eta_x [\xi_j(p)],\xi_i(\eta_x(p))\rangle_{T_{\eta_x(p)}M}
\]
for every $1\leq i,j\leq n$.
It then follows that $\Theta_x$ is a matrix of smooth functions on $M$ and
\begin{equation}\label{Eq:diffmat}
d_p \eta_x [\xi_j(p)]=\sum_{i=1}^m \theta_x^{(i,j)}(p)\xi_i(\eta_x(p))
\end{equation}
for every $1\leq j\leq n$. 
Assume that the following properties hold.
\begin{enumerate}[{\rm (R1)}]
\item $d_p \eta_x$ is isometric for every $p\in M, x\in G$.
\item $\Theta_x\in \bM_n(C)$ for every $x\in G$, and the function $x\mapsto \Theta_x$ is continuous from $G$ into $\bM_n(C)$.
\item $(\alpha_x^{\eta})^{(n)}(\Sigma)= \Theta_x \Sigma \Theta_x^T$ for every $x\in G$.
\end{enumerate}
In light of the chain rule, for $f\in \rD(M)$ we have
\[
d_p(f\circ \eta_x)=d_{\eta_x(p)}f d_p \eta_x
\]
whence (R1) implies that
\[
\|d_p (f\circ \eta_x)\|_{T_p^*M}=\|d_{\eta_x(p)} f\|_{T_{\eta_x(p)}^*M}, \quad p\in M
\]
so $\alpha^\eta_x(\rD(M))=\rD(M)$ and $\alpha^\eta_x$  is also completely isometric with respect to the operator space structure $E$.
For $1\leq j\leq n,p\in M,x\in G$ and $f\in \rD(M)$, by using \eqref{Eq:diffdef} and  \eqref{Eq:diffmat}  we find
\begin{equation}\label{Eq:diffaction}
d_p(f\circ \eta_x)[\xi_j(p)]=\xi_j(p)[f\circ\eta_x]=(d_p \eta_x)(\xi_j(p))[f]=\sum_{i=1}^n \xi_i(\eta_x(p))[f]\theta_x^{(i,j)}(p)
\end{equation}
whence
\begin{equation}\label{Eq:chainrule}
\delta(f\circ \eta_x)=(\delta(f)\circ \eta_x)\Theta_x.
\end{equation}
Moreover, for each $1\leq j\leq n$,  by \eqref{Eq:diffaction} along with (R2) we find that the functions
\begin{align*}
p\mapsto d_p(f\circ \eta_x)[\xi_j(p)], \quad x\in X
\end{align*}
converge uniformly on $M$ to
\begin{align*}
p\mapsto d_p(f\circ \eta_y)[\xi_j(p)]
\end{align*}
as $x\to y$. This implies that
\begin{align*}
\lim_{x\to y}\sup_{p\in M}\|d_p (f\circ \eta_x-f\circ \eta_y)\|_{T_p^*M}=0
\end{align*}
so that $\alpha^\eta:G\to \Aut(E)$ is continuous from $G$ into $E$. It follows that $\alpha^\eta$ satisfies Properties (A1)--(A4).

Finally, we claim that  the pair $(\delta,\Sigma)$ is $G$-equivariant. Indeed, define $\omega:G\to \Aut(\bM_{1,n}(C))$ as
\[
\omega_x(\begin{bmatrix} a_1 & \cdots & a_n \end{bmatrix})=\begin{bmatrix} a_1\circ \eta_{x}^{-1} & \cdots & a_n\circ \eta_{x}^{-1} \end{bmatrix}\Theta_{x^{-1}}
\]
for each $a_1,\ldots,a_n\in C$ and $x\in g$. Property \eqref{Eq:Ginv1} follows from \eqref{Eq:chainrule}, while \eqref{Eq:Ginv2} follows by construction. In particular, we can use \eqref{Eq:Ginv4} to find that Property \eqref{Eq:Ginv3} is a consequence of  Property (R3). 

\begin{corollary}\label{C:Poisson}
Let $M$ be an $n$-dimensional, parallelizable  smooth  manifold. Let $\Xi$ be a global frame for $M$ and let  $\Sigma\in \bM_n(C)$ be an antisymmetric matrix.  Let $G$ be a topological group and let $\eta:G\to \text{Diffeo}(M)$ be a continuous homomorphism satisfying ${\rm (R1)}$--${\rm (R3)}$. Then, the classical setting $(\rC_0(M)+\bC 1,E,\Delta_\Sigma,G,\alpha^\eta)$ admits  a faithful, $G$-equivariant strict  quantization $\{(\bM_{2+n}(C),\pi_\hbar,\beta)\}_{0<\hbar<1}$.
\end{corollary}
\begin{proof}
By the discussion above, we see that the antisymmetric Hochschild $2$-cocycle $\Delta_\Sigma$ is of differential rank at most $n$, that each $\delta_1,\ldots,\delta_n$ is bounded from $E$ into $\rC_0(M)+\bC 1$, and that the pair $(\delta,\Sigma)$ is $G$-equivariant. It thus only remains to apply Theorem \ref{T:strictquantalg}.
\end{proof}

We close this section with a concrete familiar example to illustrate the conditions of the previous theorem.

\begin{example}\label{E:translation}
Let $M=\bR^n$ equipped with its standard Riemannian structure. 
Let $\{e_1,\ldots,e_n\}$ be the standard orthonormal basis of $\bR^n$, which is an orthonormal basis for $T_p M\cong \bR^n$.  Under this identification, the derivation $(e_if)_p$ corresponds to $\frac{\partial}{\partial x_i}|_{p}$. We also denote by  $e_i:M\to TM, 1\leq i\leq n$ the corresponding constant vector fields, and choose the global frame $\Xi=\{e_1,\ldots,e_n\}$.

Let  $\Sigma\in \bM_n$ be an antisymmetric matrix.  Let $G=\bR^n$ and let $\eta:G\to \text{Diffeo}(M)$ be the homomorphism corresponding to the translation action. In this case, $\Theta_{\bm u}=\id$ for each $p\in M$ and $\bm u\in G$. Hence, Properties (R1)--(R3) all hold.  Corollary \ref{C:Poisson} is thus applicable in this situation; see also \cite[Example 1]{rieffel1990}.
\qed
\end{example}

\bibliographystyle{plain}
\bibliography{Cstarquant}
	
\end{document}